\documentclass[11pt,a4paper]{amsart}
\usepackage[T1]{fontenc}
\usepackage{lmodern}
\usepackage{amsmath,amssymb}
\usepackage{microtype}
\usepackage[hmargin=30mm,vmargin=28mm]{geometry}
\usepackage{enumitem}

\usepackage[hidelinks,bookmarksnumbered=true,pdfencoding=auto,
  pdftitle={Three steps to a focal counterexample for the second derived word}]{hyperref}
\newcommand{\F}{\mathbb F}
\newcommand{\SL}{\mathrm{SL}}
\newcommand{\gen}[1]{\langle #1\rangle}

\newtheorem{theorem}{Theorem}

\newtheorem{lemma}{Lemma}[section]
\newtheorem{corollary}[lemma]{Corollary}
\newtheorem{proposition}[lemma]{Proposition}
\theoremstyle{remark}
\newtheorem{remark}[lemma]{Remark}
\numberwithin{equation}{section}
\setlist[enumerate]{leftmargin=2.6em,label=\textup{(\alph*)},itemsep=1pt,topsep=3pt,parsep=0pt}
\title[A focal counterexample for the second derived word]
  {Three steps to a focal counterexample\\ for the second derived word}

\author{Eloisa Detomi}

\author{Andrea Lucchini}

\author{Marta Morigi}



\begin{document}
\begin{abstract}
Let $\delta_2=[[x_1,x_2],[x_3,x_4]]$ and, for a finite group $G$, let
$G_{\delta_2}$ be the set of values of $\delta_2$ in $G$.
We construct a finite group $G$ and a Sylow $17$-subgroup $P$ of $G$
such that $P\le G''$ but $P\cap G_{\delta_2}=\{1\}$.
In particular, $P\cap G''\ne\gen{P\cap G_{\delta_2}}$.
This answers in the negative a question of Shumyatsky in the Kourovka Notebook.
 Let $F$ be a free group of rank two and $N$ the kernel of an
epimorphism $F\to\SL_2(16)$. Our group is $G=F/N_3$, where $N_3$ is
obtained from $N$ by applying the operation $X\mapsto X^2=\gen{x^2:x\in X}$
three times. 
The same construction works with $\SL_2(q)$ and $p=q+1$, whenever
$q=2^n\ge16$ and $p$ is a (Fermat) prime.
We also show that three steps are needed.
 If a finite group $G$ has a metabelian normal subgroup $C$ of order
prime to $p$ with $G/C\simeq\SL_2(q)$, then every element of order $p$
in $G$ is a $\delta_2$-value. 
\end{abstract}
\maketitle

\section{Introduction}\label{sec:intro}

For a group word $w$ and a group $G$ we write $G_w$ for the set of values
of $w$ in $G$ and $w(G)=\gen{G_w}$ for the corresponding verbal subgroup.
Throughout, $[x,y]=x^{-1}y^{-1}xy$ and $x^y=y^{-1}xy$.

The focal subgroup theorem  \cite{Gor} states that
$P\cap G'=\gen{P\cap G_{[x_1,x_2]}}$ for every Sylow subgroup $P$ of a
finite group $G$. Indeed $P\cap G'$ is generated by the elements
$x^{-1}x^g=[x,g]$ with $x,x^g\in P$.
Acciarri, Fern\'andez-Alcober and Shumyatsky \cite{AFS} proved that if $w$
is an outer commutator word, $P$ is a Sylow $p$-subgroup of a finite group
$G$ and $|G|=p^a m$ with $p\nmid m$, then $P\cap w(G)$ is generated by the
elements of $P$ that are $m$th powers of $w$-values, that is,
$P\cap w(G)=\gen{P\cap G_{w^m}}$.

 Can the $m$th powers be dispensed with? In Problem~18.119 of the
Kourovka Notebook~\cite{Kourovka}, Shumyatsky asks whether, for every
multilinear commutator word $w$ (also called an outer commutator word),
each Sylow subgroup of $w(G)$ is generated by $w$-values in $G$.
Since $w(G)$ is normal in $G$, this is equivalent to asking whether 
\[
  P\cap w(G)=\gen{P\cap G_w}
\]
  for every Sylow subgroup $P$ of $G$. The answer is affirmative for
finite soluble groups by Detomi, Morigi and Shumyatsky
\cite[Proposition~1.3]{DMS}. We give a negative answer in general,
already for  the second derived word
\[
  \delta_2=[[x_1,x_2],[x_3,x_4]],\qquad \delta_2(G)=G''.
\]

\begin{theorem}\label{thm:A}
Let $q=2^n\ge16$ be such that $p=q+1$ is prime, let $S=\SL_2(q)$, let $F$
be a free group of rank two and let $N$ be the kernel of an epimorphism
$F\to S$. Define
\[
 N_0=N,\qquad N_{i+1}=N_i^2=\gen{x^2:x\in N_i},\qquad G=F/N_3 .
\]
Then $G$ is finite and every Sylow $p$-subgroup $P$ of $G$ satisfies
\[
 |P|=p,\qquad P\cap G''=P,\qquad P\cap G_{\delta_2}=\{1\}.
\]
\end{theorem}

Since $p=2^n+1$ is a Fermat prime, the known cases are $q=16,256,65536$.
For $q=16$ and $p=17$ we obtain   the following corollary.

\begin{corollary}\label{cor:1.1}
There is a finite group $G$ with $G/O_2(G)\simeq\SL_2(16)$ whose Sylow
$17$-subgroups $P$ satisfy $P\le G''$ and $P\cap G_{\delta_2}=\{1\}$.
In particular, the answer to Problem~18.119 of \cite{Kourovka} is negative.
\end{corollary}


The kernel $N/N_3$ of $G\to S$ is a $2$-group of derived length at most
three. The next result shows that derived length two does not suffice.

\begin{theorem}\label{thm:B}
Let $q,p$ and $S$ be as in Theorem~\ref{thm:A}. Let $G$ be a finite group
with a normal subgroup $C$ such that $G/C\simeq S$, $C$ is metabelian
and $p\nmid |C|$. Then every element of order $p$ in $G$ is a
$\delta_2$-value.
\end{theorem}

In particular every element of order $p$ in $F/N_2$ is a $\delta_2$-value.
Since Theorem~\ref{thm:A} excludes such values in $F/N_3$,
Theorem~\ref{thm:B} forces $N/N_3$ to have derived length exactly three. 
Thus, among extensions of $S$ by soluble groups of order prime to $p$,
the least possible derived length of the kernel in a counterexample at $p$
is exactly three.

To prove Theorem~\ref{thm:A}, suppose that a $\delta_2$-value $[A,B]$
in $F/N_3$ has order $p$, where $A$ and $B$ are commutators.
The first auxiliary group $E$ forces their images in $S$ to lie in a
dihedral subgroup. The second group $H$ detects a nonzero kernel
component in a lift of a reflection. A local central extension then
turns this component into an obstruction to order $p$ in $F/N_3$.

\section{Preliminaries}\label{sec:prelim}

\subsection{Conventions}\label{sec:conventions}
Throughout, $q=2^n\ge16$, $p=q+1$ is prime, $K=\F_q$,
$S=\SL_2(q)=\mathrm{PSL}_2(q)$, $\mathbb P^1=K\cup\{\infty\}$ is the
projective line over $K$, and
\[
  \tau\colon K\longrightarrow\F_2,\qquad
  \tau(x)=x+x^2+x^4+\cdots+x^{2^{n-1}},
\]
is the absolute trace of $K$ over $\F_2$. It is $\F_2$-linear and onto,
and $(x,y)\mapsto\tau(xy)$ is a nondegenerate $\F_2$-bilinear form on $K$.
Note that $p\ge17$, and that $n$ is even, since otherwise $3$ divides
$2^n+1$. Thus $\sqrt q$ is an integer.

For a group $X$ we write $X^2=\gen{x^2:x\in X}$. If $\pi\colon X\to S$ is
a homomorphism we often write $\bar x=\pi(x)$.

As in the introduction, $[x,y]=x^{-1}y^{-1}xy$ and $x^y=y^{-1}xy$, so that
$[x,y]=x^{-1}x^y$ and $(x^y)^z=x^{yz}$. Two kinds of actions occur in this
paper, and we use the following conventions for them.

\emph{Actions by conjugation are right actions.} Whenever an abelian
normal subgroup or normal section $\mathcal A$ of a group $G$ is regarded
as a module, $G$ acts on it by conjugation $\alpha\mapsto\alpha^g$.
If $\mathcal A$ is written additively, we also write
$\alpha\cdot g$ for $\alpha^g$ and extend the action linearly
to the integral group ring, so that
\[
 [\alpha,g]=\alpha(g-1)\qquad(\alpha\in\mathcal A,\ g\in G).
\]
Accordingly, a semidirect product $\mathcal A\rtimes D$ is formed with
respect to a right action of $D$ on $\mathcal A$, so that
$d^{-1}\alpha d=\alpha^d$. Its elements are written as products $d\alpha$
in the group, with $(d\alpha)(d'\alpha')=dd'\alpha^{d'}\alpha'$.

\emph{The natural actions of $S$ on vectors, matrices and functions
are left actions.} We write these actions as $g\cdot v$ or $gv$. 
When a normal section $\mathcal A$ of a group $G$ over $S$ is identified
with such a module $\mathcal A\simeq M$ and conjugation by $\gamma\in G$
corresponds to the action of $\bar\gamma$ in the sense that
$\gamma\alpha\gamma^{-1}$ corresponds to $\bar\gamma\cdot\alpha$, then
\[
  \alpha^\gamma\quad\text{corresponds to}\quad\bar\gamma^{-1}\cdot\alpha.
\]
In particular the two actions have the same fixed points and the same
invariant subgroups and linear functionals.

\subsection{Norm, trace and polar forms}\label{sec:norm}
For $v\in\F_{q^2}$ we write
\[
  \mathrm N(v)=v\cdot v^q=v^{q+1},\qquad \operatorname{Tr}(v)=v+v^q
\]
for the norm and the trace from $\F_{q^2}$ to $K$. Both take values in $K$.
The trace is $K$-linear and onto $K$. The norm is multiplicative but
not additive.

A quadratic form on a $K$-vector space $U$ is a map $Q\colon U\to K$
with $Q(cv)=c^2Q(v)$ for $c\in K$ such that
\[
  B_Q(v,w)=Q(v+w)-Q(v)-Q(w)
\]
is $K$-bilinear. The form $B_Q$ is called the polar form of $Q$.
It measures how far $Q$ is from being additive. In characteristic two
$B_Q(v,v)=Q(2v)-2Q(v)=0$, so $B_Q$ is alternating, and $B_Q$ does not
determine $Q$. Two quadratic forms with the same polar form differ by
an additive map.

Regard $\F_{q^2}$ as a $2$-dimensional $K$-space. Then $\mathrm N$ is a
quadratic form, since $\mathrm N(cv)=c^{q+1}\mathrm N(v)=c^2\mathrm N(v)$
for $c\in K$, and expanding $(v+w)^q(v+w)$ gives its polar form
\begin{equation}\label{eq:2.1}
 B_{\mathrm N}(v,w)=v^qw+vw^q=\operatorname{Tr}(v^qw).
\end{equation}
Similarly, on $K^2$ the form $Q_0(x,y)=xy$ has polar form
$B_{Q_0}((x,y),(x',y'))=xy'+x'y=\det\big((x,y)^T,(x',y')^T\big)$.

\subsection{The groups \texorpdfstring{$F/N_i$}{F/Ni}}\label{sec:groups}
\begin{lemma}\label{lem:2.1}
Put $d_i=[F:N_i]$. Then $N_i$ is free of rank $1+d_i$ and
\[
 d_0=q(q^2-1),\qquad d_{i+1}=d_i\,2^{1+d_i}.
\]
In particular each $F/N_i$ is finite, $N/N_i$ is a $2$-group of derived
length at most $i$, and every Sylow $p$-subgroup of $F/N_i$ has order $p$.
\end{lemma}

\begin{proof}
By the Nielsen--Schreier theorem a subgroup of index $d$ in $F$ is free
of rank $1+d$. For any group $Y$ the quotient $Y/Y^2$ is the largest
elementary abelian $2$-quotient of $Y$, so
$[N_i:N_{i+1}]=2^{\operatorname{rank}N_i}=2^{1+d_i}$.
The factors $N_i/N_{i+1}$ are elementary abelian $2$-groups, which gives
the remaining assertions, since $|S|_p=p$.
\end{proof}

\subsection{Sylow \texorpdfstring{$p$}{p}-subgroups of
\texorpdfstring{$\SL_2(q)$}{SL2(q)}}\label{sec:sylow}
\begin{lemma}\label{lem:2.2}
Let $Q$ be a Sylow $p$-subgroup of $S$. Then the following hold. 
\begin{enumerate}
\item $|Q|=p$. Every $1\ne x\in Q$ has centralizer $Q$ in $S$ and no
eigenvector in $K^2$. The group $Q$ acts regularly on $\mathbb P^1$.
\item $N_S(Q)$ is dihedral of order $2p$, and its involutions invert $Q$.
\item Every involution of $S$ is conjugate to the translation
$u_1\colon t\mapsto t+1$, and has exactly one fixed point on $\mathbb P^1$.
\end{enumerate}
\end{lemma}

\begin{proof}
Identify $K^2$ with $\F_{q^2}$. Multiplication by the elements of norm one
gives a cyclic subgroup of order $q+1=p$ of $S$, hence a Sylow
$p$-subgroup, and all Sylow $p$-subgroups are conjugate. A nonidentity
element $x\in Q$ generates $\F_{q^2}$ as a $K$-algebra, so it has no
eigenline over $K$, and its centralizer in $M_2(K)$ is $\F_{q^2}$.
Hence $C_S(x)=Q$. Since $Q$ has order $p=|\mathbb P^1|$ and no nonidentity element
of $Q$ has a fixed point, $Q$ acts regularly on $\mathbb P^1$.

An element of $N_S(Q)$ permutes the two eigenlines of $Q$ over $\F_{q^2}$.
An element of $S$ fixing both is diagonal in an eigenbasis, hence centralizes
$Q$ and lies in $Q$. Therefore $|N_S(Q)|\le2p$. The Frobenius map
$\sigma\colon v\mapsto v^q$ of $\F_{q^2}$ is $K$-linear and inverts
$Q$. Since $\sigma^2=1$, we have $(\det\sigma)^2=1$ and hence
$\det\sigma=1$ in characteristic two.
This proves (b). For (c), an involution of $S$ is unipotent, hence conjugate
to $\bigl(\begin{smallmatrix}1&b\\0&1\end{smallmatrix}\bigr)$ with
$b\ne0$, and conjugating by a diagonal matrix with entries $c,c^{-1}$
multiplies $b$ by $c^2$. Every element of $K$ is a square.
The translation $u_1$ fixes only $\infty$.
\end{proof}

We call the involutions in $N_S(Q)$ \emph{reflections} and the elements
of $Q$ \emph{rotations}.

\subsection{Fixed-point-free kernels}\label{sec:free}
\begin{lemma}\label{lem:2.3}
Let $G$ be a finite group and $M\trianglelefteq G$ a $2$-subgroup with
a $G$-invariant series $M=M_0\ge M_1\ge\cdots\ge M_k=1$ with abelian
factors. Let $p$ be an odd prime and assume that every element of order
$p$ of $G$ acts without nonzero fixed points on every factor $M_j/M_{j+1}$.
Then the following hold. 
\begin{enumerate}
\item $C_M(x)=1$ for every $x\in G$ of order $p$.
\item If $u\in G$ and $uM$ has order $p$ in $G/M$, then $u$ has order $p$.
\item If $u$ is as in (b), $r\in G$, $r^2\in M$ and $u^r\in u^{-1}M$,
then $rM$ contains an involution $r_0$ with $u^{r_0}=u^{-1}$.
\end{enumerate}
\end{lemma}

\begin{proof}
(a) If $m\in C_M(x)$ and $m\in M_j$, then $mM_{j+1}$ is fixed by $x$,
so $m\in M_{j+1}$. By induction $m=1$.

(b) The order of $u$ is divisible by $p$. Choose $x\in\gen u$ of order
$p$. Then $u^p\in M$ commutes with $x$, so $u^p=1$ by (a).

(c) By (b), $\gen u$ is a Sylow $p$-subgroup of $M\gen u$, and $r$
normalizes $M\gen u$.
By Sylow's theorem $\gen{u}^r=\gen{u}^m$ for some $m\in M$,
since $M\gen u=\gen u M$ and $\gen u$ normalizes itself.
Thus $r_0=rm^{-1}\in rM$ normalizes $\gen u$. 
As $M\cap\gen u=1$ and $u^{r_0}\in u^{-1}M$, we get
$u^{r_0}=u^{-1}$. Then $r_0^2\in M$ centralizes $u$,
so ${r_0}^2=1$ by (a).
\end{proof}

\subsection{Varying a commutator}\label{sec:vary}
\begin{lemma}\label{lem:2.4}
Let $G$ be a finite group, $\mathcal A\trianglelefteq G$ an abelian normal
subgroup and $a,b\in G$. Let $\Delta\le G/\mathcal A$ be the subgroup
generated by $a\mathcal A$ and $b\mathcal A$, and let $[\mathcal A,\Delta]$
be the subgroup of $\mathcal A$ generated by the commutators $[\alpha,g]$
with $\alpha\in\mathcal A$ and $g\in G$ mapping into $\Delta$.
If $\alpha$ and $\beta$ are chosen independently and uniformly in
$\mathcal A$, then $[a\alpha,b\beta]$ is uniformly distributed on the
coset $[a,b]\,[\mathcal A,\Delta]$.
\end{lemma}

Thus, as the entries vary in their respective cosets modulo $\mathcal A$,
the commutator takes every value in $[a,b]\,[\mathcal A,\Delta]$ equally often. 

\begin{proof}
Since $\mathcal A$ is normal, we may sample the same two cosets by taking
$X=\alpha a$ and $Y=\beta b$ with $\alpha,\beta$ independent and uniform
in $\mathcal A$. Writing $\mathcal A$ additively, we have
\[
  XY=(\alpha+\beta^{a^{-1}})ab,\qquad
  YX=(\beta+\alpha^{b^{-1}})ba .
\]
It follows from $[X,Y]=(YX)^{-1}XY$ that
\[
  [X,Y]=[a,b]\big(\alpha-\alpha^{b^{-1}}+\beta^{a^{-1}}-\beta\big)^{ab}.
\]
The expression in parentheses defines a homomorphism
$\mathcal A\times\mathcal A\to\mathcal A$ with image
\[
  \mathcal A(b-1)+\mathcal A(a-1)=[\mathcal A,\Delta].
\]
Indeed, the action on $\mathcal A$ factors through $G/\mathcal A$, and
the equality follows by applying $\mathcal A(g^{-1}-1)=\mathcal A(g-1)$
and $gh-1=(g-1)+g(h-1)$ to words in the generators of $\Delta$.
The image is $\Delta$-invariant, so conjugating by $ab$ preserves it.
All nonempty fibres of the homomorphism have the same size, proving
the assertion.
\end{proof}

\subsection{Lifts of the translation group}\label{sec:translations}
\begin{lemma}\label{lem:2.5}
Let $Y$ be a finite group with a central subgroup $Z_Y$ such that
$Y/Z_Y\simeq(K,+)$. Suppose that a group acts on $Y$ by automorphisms
that fix $Z_Y$ pointwise and induce on $Y/Z_Y\simeq K$ the multiplications
by all nonzero scalars. Then $Y$ is abelian.
\end{lemma}

\begin{proof}
For $x,y\in Y$ we have $[x,y],y^2\in Z_Y$, so $[x,y]^2=[x,y^2]=1$.
Hence the commutator induces an $\F_2$-bilinear pairing
$b\colon K\times K\to\Omega_1(Z_Y)$, and this pairing is invariant
under multiplication of both arguments by any nonzero scalar.
 For $a\in K^\times$, invariance gives $b(ax,y)=b(x,a^{-1}y)$.
Let $\theta$ generate $K^\times$. Expanding $b((\theta+1)x,y)$ by
additivity and applying the preceding identity gives
\[
 b\big(x,((\theta+1)^{-1}+\theta^{-1}+1)y\big)=0.
\]
The scalar is $(\theta^2+\theta+1)/(\theta(\theta+1))\ne0$, since
$\theta$ has order $q-1>3$. Hence $b=0$ and $Y$ is abelian. 
\end{proof}

\subsection{Explicit generators}\label{sec:generators}
Although Theorem~\ref{thm:A} holds for every epimorphism $F\to S$,
the auxiliary groups are built on an explicit one. Let $\theta$ be a
generator of $K^\times$, let $x,y$ be free generators of $F$ and define
$F\to S$ by
\[
 x\longmapsto d=\begin{pmatrix}\theta&0\\0&\theta^{-1}\end{pmatrix},
 \qquad y\longmapsto j=\begin{pmatrix}0&1\\1&1\end{pmatrix}.
\]
This is onto. Write $u_s$ for the translation $t\mapsto t+s$ and $w$ for
$t\mapsto 1/t$ on $\mathbb P^1$. Then $j=wu_1$ and
$j^{-1}djd=u_{1+\theta^{-2}}$. Conjugating by powers of $d$ gives all
translations (as $\theta^2$ also generates $K^\times$), hence also $w$.
In matrix form $u_s=\bigl(\begin{smallmatrix}1&s\\0&1\end{smallmatrix}\bigr)$
and $w=\bigl(\begin{smallmatrix}0&1\\1&0\end{smallmatrix}\bigr)$, so
$wu_sw=\bigl(\begin{smallmatrix}1&0\\s&1\end{smallmatrix}\bigr)$ is lower
unitriangular. Since $\SL_2(K)$ is generated by the upper and lower
unitriangular matrices, these elements generate $S$.

For $q=16$ one may take $K=\F_2[t]/(f)$ with $f(t)=t^4+t+1$ and
$\theta$ the image of $t$. Indeed $f$ has no root in $\F_2$ and is not
divisible by $t^2+t+1$, the only irreducible quadratic over $\F_2$, so
$f$ is irreducible. Since $\theta^3\ne1$ and $\theta^5=\theta^2+\theta\ne1$,
$\theta$ has order $15$.

\section{Proof of Theorem~\ref{thm:A}}\label{sec:A}

In this section we prove Theorem~\ref{thm:A}, assuming the existence of two
auxiliary groups $E$ and $H$. Their properties are stated in the following
proposition. Their construction is postponed to Sections~\ref{sec:E}
and~\ref{sec:H}.

\begin{proposition}\label{prop:3.1}
There exist finite groups $E$ and $H$ and epimorphisms $\pi_E\colon E\to S$
and $\pi_H\colon H\to S$ with kernels $\mathcal N_E$ and $\mathcal N_H$
satisfying $(\mathcal N_E^2)^2=(\mathcal N_H^2)^2=1$. The following properties hold.
\begin{enumerate}[label=\textup{(\roman*)}]
\item If $a,b\in E$ and $[a,b]$ has order $p$, then $\pi_E(a)$ and $\pi_E(b)$
normalize $\gen{\pi_E([a,b])}$.
\item No commutator in $H$ inverts an element of order $p$.
\item There is an $H$-invariant series
$\mathcal N_H=M_0\ge M_1\ge M_2=1$ with elementary abelian factors,
and every element of order $p$ in $H$ acts without nonzero fixed points on
$M_0/M_1$ and on $M_1$.
\end{enumerate}
\end{proposition}

Fix an epimorphism $F\to S$ with kernel $N$ and define $N_i$ as in
Theorem~\ref{thm:A}. Bars denote images in $S$.

\subsection{Reduction to a dihedral action}
In the proof of Theorem~\ref{thm:A}, Proposition~\ref{prop:3.1} is used only
through the following lemma. Part~(i) ensures that the images of $A$ and $B$
in $S$ generate a dihedral group, and parts~(ii) and~(iii) give $z\ne0$.

\begin{lemma}\label{lem:3.2}
Assume Proposition~\ref{prop:3.1}. Let $V=(\F_{q^2},+)$ and let
\[
 D=\langle u,r\mid u^p=r^2=1,\ u^r=u^{-1}\rangle
\]
be the dihedral group of order $2p$. If $F/N_3$ contains a $\delta_2$-value
of order $p$, then there exist a subgroup $F_*\le F$ containing $N_1$,
elements $A,B\in F_*$, a primitive $p$th root of unity $\xi\in\F_{q^2}$
and a homomorphism $\varphi\colon F_*\longrightarrow V\rtimes D$,
where the semidirect product is formed with respect to the right action
of $D$ on $V$ given by $v^u=\xi v$, $v^r=v^q$ for $v\in V$.
These data satisfy the following conditions. 
\begin{enumerate}[label=\textup{(\alph*)}]
\item The image of $[A,B]$ in $F/N_3$ has order $p$.
\item $\varphi(N_1)\le V$.
\item $\varphi(A)=rz$ and $\varphi(B)=u$ for some $0\ne z\in V$.
\end{enumerate}
\end{lemma}

The action of $D$ on $V$ is well defined. Indeed, $v^{r^2}=v^{q^2}=v$,
$v^{u^p}=\xi^p v=v$, and $((v^r)^u)^r=(\xi v^q)^q=\xi^q v
=\xi^{-1}v=v^{u^{-1}}$, because $\xi$ has norm $\xi^{q+1}=1$.

\begin{proof}
\textit{Step 1. Reduction to a dihedral subgroup of $S$.}
Let $x,y$ be the free generators of $F$. Since $F$ is free, choosing
preimages of $\bar x,\bar y$ in $E$ and in $H$ defines homomorphisms
$\alpha_E\colon F\to E$ and $\alpha_H\colon F\to H$ such that
$\pi_E\alpha_E$ and $\pi_H\alpha_H$ are the given epimorphism $F\to S$.
Neither lift is required to be surjective. 
The homomorphisms $\alpha_E$ and $\alpha_H$ map $N$ into the respective
kernels $\mathcal N_E$ and $\mathcal N_H$, so both kill $N_2$ by
Proposition~\ref{prop:3.1}. 

Lift the four entries of the given $\delta_2$-value to $F$. This gives
commutators $A,B\in F$ such that $[A,B]$ has order $p$ modulo $N_3$, so
(a) holds. Since $N/N_3$ is a $2$-group, $[\bar A,\bar B]$ also has order
$p$, and hence so does $\alpha_E([A,B])$. By Proposition~\ref{prop:3.1}(i),
$\bar A$ and $\bar B$ lie in $N_S(Q)$, where $Q=\gen{[\bar A,\bar B]}$.
By Lemma~\ref{lem:2.2}(b), $N_S(Q)$ is dihedral of order $2p$. 

Since two rotations commute, at least one of $\bar A,\bar B$ is a reflection.
Interchanging $A$ and $B$ inverts $[A,B]$, and $[A,A^{-1}B]=[A,B]$.
So after interchanging $A$ and $B$ if necessary, and replacing $B$ by
$A^{-1}B$ if both are reflections, we may assume that $\bar A$ is a
reflection, $\bar B$ generates $Q$, and $A$ is still a commutator in $F$.
(From now on we do not use that $B$ is a commutator.)

\textit{Step 2. A nontrivial kernel component in $H$.}
Put $a=\alpha_H(A)$ and $u=\alpha_H(B)$. By Proposition~\ref{prop:3.1}(iii),
Lemma~\ref{lem:2.3} applies to $G=H$ and $M=M_0$. By
Lemma~\ref{lem:2.3}(b), $u$ has order $p$. Since $a^2\in M_0$ and
$u^a\in u^{-1}M_0$, Lemma~\ref{lem:2.3}(c) gives an involution $r\in aM_0$
with $u^r=u^{-1}$. The subgroup $D=\gen{u,r}$ maps isomorphically onto
$N_S(Q)$, and we identify it with the dihedral group in the statement.
Write $a=rv$ with $v\in M_0$. Since $a$ is a commutator,
Proposition~\ref{prop:3.1}(ii) gives $a\ne r$, so $v\ne1$.
Choose $i\in\{0,1\}$ with $v\in M_i\setminus M_{i+1}$.

\textit{Step 3. Passing to the natural dihedral module.}
Set $U=M_i/M_{i+1}$, written additively. Conjugation makes $U$ a right
$\F_2D$-module, $w\mapsto w^d$, and $v_0=vM_{i+1}\ne0$.
We seek a $D$-module map $U\to V$ that does not vanish at $v_0$.
We first construct a linear map that intertwines the action of $u$ with
multiplication by a primitive $p$th root of unity. We then use the action
of $r$ to make the map $D$-equivariant. 
Since $p$ is odd and divides $q^2-1$, the field $\F_{q^2}$ contains the
$p$th roots of unity and $p$ is invertible in it. Choose an $\F_2$-linear
map $\mu\colon U\to\F_2\subseteq\F_{q^2}$ with $\mu(v_0)\ne0$, and for each
$p$th root of unity $\xi$ put
\[
 \mu_\xi(w)=\frac{1}{p}\sum_{j=0}^{p-1}\xi^{-j}\mu\bigl(w^{u^j}\bigr)
 \qquad(w\in U).
\]
Then $\mu_\xi(w^u)=\xi\mu_\xi(w)$, and $\sum_\xi\mu_\xi=\mu$ since
$\sum_\xi\xi^{-j}=0$ for $p\nmid j$. Moreover $\mu_1=0$, because
$\sum_j w^{u^j}$ is fixed by $u$ and hence zero by
Proposition~\ref{prop:3.1}(iii). So $\mu_\xi(v_0)\ne0$ for some $\xi\ne1$,
which is a primitive $p$th root of unity as $p$ is prime.
Fix this $\xi$ and put $\lambda=\mu_\xi$. Thus $\lambda(w^u)=\xi\lambda(w)$
for every $w\in U$ and $\lambda(v_0)\ne0$. For $t\in\F_{q^2}$ define
\[
 f_t(w)=t\lambda(w)+\bigl(t\lambda(w^r)\bigr)^q
 \qquad(w\in U).
\]
Since $ur=ru^{-1}$, we have $w^{ur}=(w^r)^{u^{-1}}$, so
$\lambda(w^{ur})=\xi^{-1}\lambda(w^r)$. Together with $\xi^{-q}=\xi$ this
gives $f_t(w^u)=\xi f_t(w)=f_t(w)^u$. Using $r^2=1$ and $c^{q^2}=c$ for
$c\in\F_{q^2}$ we get $f_t(w^r)=f_t(w)^q=f_t(w)^r$.
Thus $f_t\colon U\to V$ is a homomorphism of right $D$-modules.
As a function of $t$, $f_t(v_0)$ is a polynomial of degree at most $q<q^2$
whose coefficient of $t$ is $\lambda(v_0)\ne0$. Hence we may choose $t$ with
$z=f_t(v_0)\ne0$.

Put $F_*=\alpha_H^{-1}(DM_i)$. It contains $A$ and $B$, and it contains $N_1$
because $\alpha_H(N_1)\le M_0^2\le M_1\le M_i$. Here $M_0^2\le M_1$ as
$M_0/M_1$ is elementary abelian. Since $M_i\cap D=1$, every element of
$DM_i$ can be written uniquely as $dm$ with $d\in D$ and $m\in M_i$.
  Define $\psi\colon DM_i\to V\rtimes D$ by
$\psi(dm)=d\,f_t(mM_{i+1})$. This is a homomorphism because 
$(dm)(d'm')=dd'm^{d'}m'$ and the map $f_t$ on $M_i/M_{i+1}$ is
additive and $D$-equivariant. We take the composite 
\[
 \varphi\colon F_*\xrightarrow{\alpha_H}DM_i
 \xrightarrow{\psi}V\rtimes D. 
\]
Properties (b) and (c) hold since
$\alpha_H(N_1)\le M_i$, $\alpha_H(A)=rv$ and $\alpha_H(B)=u$.
\end{proof}

\subsection{The local lift}

\begin{lemma}\label{lem:3.3}
Let $V$, $D$ and $\xi$ be as in Lemma~\ref{lem:3.2}. Let $N_1\le F_*\le F$,
let $A,B\in F_*$, and let $\varphi\colon F_*\to V\rtimes D$ be a
homomorphism with
\[
 \varphi(N_1)\le V,\qquad \varphi(A)=rz,\qquad \varphi(B)=u
 \qquad (0\ne z\in V).
\]
Then $[A,B]^p\notin N_3$.
\end{lemma}

\begin{proof}
We construct a lift of $\varphi$ that kills $N_3$ and sends $[A,B]$ to an
element of order $2p$. Let
\[
 L=\{(v,s)\in\F_{q^2}^2:s+s^q=v^{q+1}\},\qquad
 (v,s)(w,s')=(v+w,s+s'+v^qw).
\]
The cross term $v^qw$ is biadditive, so the multiplication is associative on
$\F_{q^2}^2$. In the notation of Section~\ref{sec:norm}, the defining
condition of $L$ reads $\operatorname{Tr}(s)=\mathrm N(v)$, and $L$ is
closed under the multiplication because the trace of the cross term is the
polar form of the norm~\eqref{eq:2.1}. Explicitly, if $(v,s),(w,s')\in L$,
then using $(v^qw)^q=v^{q^2}w^q=vw^q$,
\[
 \operatorname{Tr}(s+s'+v^qw)=\operatorname{Tr}(s)+\operatorname{Tr}(s')
 +v^qw+vw^q=\mathrm N(v)+\mathrm N(w)+B_{\mathrm N}(v,w)=\mathrm N(v+w).
\]
The identity is $(0,0)$ and the inverse of $(v,s)$ is $(v,s+v^{q+1})=(v,s^q)$.
The projection $(v,s)\mapsto v$ is onto $V$ because the trace $\F_{q^2}\to K$
is onto, and its kernel $Z_L=\{(0,s):s\in K\}$ is central and elementary
abelian. It is easy to check that the maps
\[
 (v,s)^u=(\xi v,s),\qquad (v,s)^r=(v^q,s^q)
\]
are automorphisms of $L$. Moreover they define a right action of $D$ (the
relations are checked as for $V$), induce the given action on $V$ and fix
$Z_L$ pointwise, since $s^q=s$ for $s\in K$. Thus $L\rtimes D$, of order
$2pq^3$, maps onto $V\rtimes D$ with central kernel $Z_L$.
Note that $(v,s)^2=(0,v^{q+1})$, so $L$ has exponent dividing $4$ and
$L^2\le Z_L$.

\textit{Lifting.}
By the Nielsen--Schreier theorem $F_*$ is free. Lifting the images of a
free basis gives a homomorphism $\widehat\varphi\colon F_*\to L\rtimes D$
over $\varphi$. Since $\varphi(N_1)\le V$, we have
\[
 \widehat\varphi(N_1)\le L,\qquad
 \widehat\varphi(N_2)\le L^2\le Z_L,\qquad
 \widehat\varphi(N_3)\le Z_L^2=1.
\]
Write $\widehat\varphi(A)=r\widehat z$ and $\widehat\varphi(B)=uc$ with
$\widehat z=(z,s)\in L$ and $c\in Z_L$. As $c$ is central,
$\widehat\varphi([A,B])=[r\widehat z,u]$. Since $z\ne0$, the element
$\widehat z^2=(0,z^{q+1})$ is a central involution.

\textit{The order of the commutator.}
 Since $r$ inverts $u$ and
$\widehat z^{-1}=\widehat z^2\widehat z$, we have
\[
 [r\widehat z,u]=\widehat z^{-1}u\widehat z u=\widehat z^2(\widehat z u)^2.
\]
In $V\rtimes D$, writing the vector first, we have
\[
 (zu)^p=\left(\sum_{i=0}^{p-1}\xi^{-i}z\right)u^p=1,
\]
since $u^izu^{-i}=\xi^{-i}z$ and $\xi$ is a primitive $p$th root of unity. Thus $(\widehat z u)^p\in Z_L$, which has exponent
two. As $\widehat z^2$ is central and $p$ is odd, we obtain
\[
 [r\widehat z,u]^p=(\widehat z^2)^p\bigl((\widehat z u)^p\bigr)^2
 =\widehat z^2\ne1.
\]
Since $[r\widehat z,u]$ maps to $u^2$ in $D$, it has order $2p$.
As $\widehat\varphi$ kills $N_3$, it follows that $[A,B]^p\notin N_3$. 
\end{proof}

\subsection{Conclusion}

\begin{proof}[Proof of Theorem~\ref{thm:A}]
By Lemma~\ref{lem:2.1}, $G=F/N_3$ is finite, its kernel $N/N_3$ over $S$
is a $2$-group and $|P|=p$. Since $S$ is perfect, $G''$ maps onto $S$,
so $G/G''$ is a $2$-group and $P\le G''$. If $G$ contained a $\delta_2$-value
of order $p$, Lemma~\ref{lem:3.2} would provide $F_*$, $A$, $B$ and $\varphi$
satisfying (a), (b) and (c). By (a), $[A,B]^p\in N_3$. On the other hand,
(b) and (c) are the hypotheses of Lemma~\ref{lem:3.3}, which therefore gives
$[A,B]^p\notin N_3$, a contradiction. Since every nonidentity element of $P$
has order $p$, we conclude that $P\cap G_{\delta_2}=\{1\}$.
\end{proof}

It remains to prove Proposition~\ref{prop:3.1}.

\section{The auxiliary group \texorpdfstring{$E$}{E}}\label{sec:E}

In this section we construct $E$ and prove Proposition~\ref{prop:3.1}(i).
The group $E$ is generated by two explicit rational $q^2\times q^2$
matrices lifting the generators $d$ and $j$ of $S$ from
Section~\ref{sec:generators}. It normalizes a group $R$ of signed
monomial matrices, whose quotient $R/W$, where $W=\{\pm I\}$, is
isomorphic to the space of trace-zero $2\times 2$ matrices over $K$.
Let $a,b\in E$ be such that $[a,b]$ has order $p$, and let
$\bar a=\pi_E(a)$ and $\bar b=\pi_E(b)$ be their images in $S$.
A trace computation shows that $\gen{\bar a,\bar b}$ fixes a nonzero
linear functional on this space, and this forces $\gen{\bar a,\bar b}$
to normalize $\gen{[\bar a,\bar b]}$.

Throughout this section $\chi(t)=(-1)^{\tau(t)}$ for $t\in K$.

\subsection{The matrices}\label{sec:E-matrices}
On the rational vector space with basis $(e_{t,z})_{t,z\in K}$ define
\[
  \widehat d e_{t,z}=e_{\theta^2t,z},\qquad
  \widehat{\jmath}e_{t,z}=\frac1{\sqrt q}\sum_{u\in K}
          \chi\bigl(u(t+z)\bigr)e_{u,z+u},\qquad
  E=\gen{\widehat d,\widehat{\jmath}}.
\]
For $x,y,s\in K$ put
\[
  P(x,y)e_{t,z}=\chi(yt)\,e_{t+x,z},\qquad
  C_se_{t,z}=\chi(sz)\,e_{t,z+s},
\]
and write $P(v)=P(x,y)$ for $v=(x,y)\in K^2$. Every $P(v)$ commutes
with every $C_s$, and a direct computation gives
\begin{equation}\label{eq:4.1}
  P(x,y)P(x',y')=\chi(yx')P(x+x',y+y'),\qquad
  C_sC_{s'}=\chi(ss')C_{s+s'}.
\end{equation}
Hence
\[
  R=\{\pm P(v)C_s:v\in K^2,\ s\in K\}
\]
is a group of order $2q^3$. Moreover
\begin{equation}\label{eq:4.2}
  P(w)P(v)P(w)^{-1}=\chi(\det(w,v))\,P(v)\qquad(v,w\in K^2),
\end{equation}
where $\det((x,y),(x',y'))=xy'+x'y$. By \eqref{eq:4.1} and
\eqref{eq:4.2}, $W=\{\pm I\}$ is central in $R$ and contains all
squares and commutators of $R$. The bilinear form
$(w,v)\mapsto\tau(\det(w,v))$ on $K^2$ is nondegenerate, because
$(a,b)\mapsto\tau(ab)$ is nondegenerate on $K$. Taking $v=(x',0)$
and $v=(0,y')$ shows that $w=0$ if $w$ pairs trivially with all of $K^2$.

\subsection{The map onto \texorpdfstring{$S$}{S}}\label{sec:E-map}
  We shall construct the epimorphism $\pi_E\colon E\to S$ by identifying $R/W$
with the additive group of $\mathfrak{sl}_2(K)$, the $3$-dimensional
$K$-space of trace-zero matrices in $\mathrm M_2(K)$. By \eqref{eq:4.1}
the correspondence
\[
  P(x,y)C_sW\longleftrightarrow U(x,y,s)=
  \begin{pmatrix}s&x\\ y&s\end{pmatrix}
\]
is a group isomorphism. We claim that, for $g=d,j$, the matrix
$\widehat g$ normalizes $R$ and
\[
  \rho W\longleftrightarrow U
  \quad\Longrightarrow\quad
  (\widehat g\rho\widehat g^{-1})W\longleftrightarrow gUg^{-1}
  \qquad(\rho\in R).
\]
For $\widehat d$ this follows directly from its definition.
To see how $\widehat{\jmath}$ acts, recall from
Section~\ref{sec:generators} that $j=wu_1$. Thus
\[
 j=\ell w,\qquad
 \ell=wu_1w=\begin{pmatrix}1&0\\1&1\end{pmatrix},
 \qquad w=\begin{pmatrix}0&1\\1&0\end{pmatrix}.
\]

Conjugation by $w$ interchanges $x$ and $y$ in $U(x,y,s)$.
We therefore seek an operator $\mathcal F$ that preserves the second
index and interchanges translations $P(x,0)$ and sign changes $P(0,x)$
by conjugation. For fixed $z$, the vector $e_{0,z}$ is fixed by all
sign changes, so its image must be fixed by all translations.
We take the normalized sum of all $e_{u,z}$. Since
$e_{t,z}=P(t,0)e_{0,z}$, this forces
\[
 \mathcal F e_{t,z}=P(0,t)\mathcal F e_{0,z}
    =\frac1{\sqrt q}\sum_{u\in K}\chi(ut)e_{u,z}.
\]
This is the finite Fourier transform in the first variable. Changing
the summation index by $x$ gives $P(x,0)\mathcal F=\mathcal F P(0,x)$,
and $P(0,x)\mathcal F=\mathcal F P(x,0)$ follows directly.
The coefficient of $e_{v,z}$ in $\mathcal F^2e_{t,z}$ is
$q^{-1}\sum_{u\in K}\chi(u(t+v))$. It is $1$ for $v=t$ and $0$
otherwise, since for $v\ne t$ translating $u$ by any $b$ with
$\chi(b(t+v))=-1$ changes the sign of the sum. Such a $b$ exists by
nondegeneracy of the trace pairing. Thus $\mathcal F^2=I$.

It remains to account for $\ell$, which sends $U(x,y,s)$ to
$U(x,x+y,s+x)$ by conjugation. Put $Te_{t,z}=C_t e_{t,z}$.
By definition $\widehat{\jmath}=T\mathcal F$. The matrices
$\widehat d,\mathcal F,T$ commute with every $C_s$, and $T^4=I$
by \eqref{eq:4.1}. Since $P(x,y)=P(x,0)P(0,y)$ and
$C_{t+x}C_t^{-1}=\chi(tx)C_x$, we obtain
\[
 \mathcal F P(x,y)\mathcal F^{-1}=\chi(xy)P(y,x),\qquad
 T P(x,y)T^{-1}=P(x,x+y)C_x .
\]
Together with the calculation for $\widehat d$ this gives%

\begin{equation}\label{eq:4.3}
 \widehat d P(x,y)\widehat d^{-1}=P(\theta^2x,\theta^{-2}y),
 \qquad
 \widehat{\jmath}P(x,y)\widehat{\jmath}^{-1}
       =\chi(xy)P(y,x+y)C_y .
\end{equation}
Thus $E$ normalizes $R$ and commutes with every $C_s$, and $RE$ is a
group containing $R$ as a normal subgroup.
Modulo $W$ the sign disappears, and the two images of $U(x,y,s)$
are $U(\theta^2x,\theta^{-2}y,s)$ and $U(y,x+y,s+y)$, as claimed. 

The conjugation action of $S$ on $\mathfrak{sl}_2(K)$ is faithful,
since only scalars commute with both matrix units
$E_{12}=\left(\begin{smallmatrix}0&1\\0&0\end{smallmatrix}\right)$
and $E_{21}=\left(\begin{smallmatrix}0&0\\1&0\end{smallmatrix}\right)$, and the only scalar in $S$ is $I$.
Since $\gen{d,j}=S$, there is therefore an epimorphism $\pi_E\colon E\to S$
with $\pi_E(\widehat d)=d$ and $\pi_E(\widehat{\jmath})=j$ such that,
for $\gamma\in E$, conjugation $\rho\mapsto\gamma\rho\gamma^{-1}$ on
$R/W$ corresponds to $U\mapsto\bar\gamma U\bar\gamma^{-1}$. It extends
to $RE\to S$ with $R$ in the kernel, since $R$ acts trivially on the
abelian group $R/W$. In the right-action convention of
Section~\ref{sec:conventions}, the conjugation action
$\rho\mapsto\rho^\gamma$ thus corresponds to
$U\mapsto\bar\gamma^{-1}U\bar\gamma$.

On $\mathfrak{sl}_2(K)/KI$, with coordinates $(x,y)$,
the left action $U\mapsto gUg^{-1}$ of $g\in S$ is given 
by the matrix $g^{[2]}$ obtained by squaring its entries.
Indeed, this holds for $d$ and $j$ by \eqref{eq:4.3}, and
$g\mapsto g^{[2]}$ is a homomorphism.
The corresponding right action is given by $(g^{-1})^{[2]}$. 
Since $g\mapsto g^{[2]}$ is an automorphism of $S$, an element of
order $p$ in $S$ fixes no nonzero vector of $\mathfrak{sl}_2(K)/KI$,
by Lemma~\ref{lem:2.2}(a).

\subsection{Blocks and the kernel}\label{sec:E-kernel}
Put $Z_C=\{\pm C_s:s\in K\}$. By \eqref{eq:4.1} this is an abelian
group of order $2q$, and $C_s^4=I$. Over $\mathbb Q(i)$ its elements
are therefore simultaneously diagonalizable, so the whole space is
the direct sum of the common eigenspaces
\[
 B_\lambda=\{v:gv=\lambda(g)v\text{ for all }g\in Z_C\},
\]
where $\lambda$ runs over the characters of $Z_C$. We call the
nonzero $B_\lambda$ the \emph{blocks}.

\begin{samepage}
\begin{lemma}\label{lem:4.1}
There are exactly $q$ blocks. Each block $B_\lambda$ has dimension $q$,
is defined over $\mathbb Q(i)$ and is invariant under every matrix
commuting with all $C_s$, in particular under $R$ and $E$. On
$B_\lambda$ we have, for $v,w\in K^2$ and $s\in K$,
\begin{gather}
 \pm P(v)C_s=\pm\lambda(C_s)P(v),\label{eq:4.4}\\
 \operatorname{tr}\bigl(P(v)^{-1}P(w)\bigr)=q
        \text{ if }v=w,\text{ and }0\text{ otherwise}.\label{eq:4.5}
\end{gather}
Moreover the restrictions of the $q^2$ matrices $P(v)$ form a basis
of $\operatorname{End}(B_\lambda)$.
\end{lemma}
\end{samepage}

\begin{proof}
The eigenvalues of the $C_s$ lie in $\{\pm1,\pm i\}$, so the blocks are
defined over $\mathbb Q(i)$. A matrix commuting with all $C_s$ preserves
their common eigenspaces, and \eqref{eq:4.4} holds by the definition
of $B_\lambda$.

If $\lambda(-I)=1$, then $v=-v$ for every $v\in B_\lambda$, so
$B_\lambda=0$.
Of the $2q$ characters of $Z_C$, precisely $q$ factor through
$Z_C/\{\pm I\}$, since this quotient is abelian of order $q$.
The remaining $q$ characters have $\lambda(-I)=-1$. 
The projection onto $B_\lambda$ is
\[
 \pi_\lambda=\frac{1}{2q}\sum_{g\in Z_C}\lambda(g)^{-1}g,
 \qquad\text{and it satisfies}\qquad
 \pi_\lambda g=\lambda(g)\,\pi_\lambda .
\]
For each $t\in K$ the span $W_t$ of the $e_{t,z}$, $z\in K$, is
invariant under every $C_s$, and $C_se_{t,0}=e_{t,s}$. Hence
$\pi_\lambda$ maps $W_t$ into itself, and
$W_t\cap B_\lambda=\pi_\lambda W_t$ is spanned by
$f_{t,\lambda}=\pi_\lambda e_{t,0}$, since
$\pi_\lambda C_se_{t,0}=\lambda(C_s)f_{t,\lambda}$.
Thus each character occurs with multiplicity at most one in $W_t$. 
As $\dim W_t=q$, each of the $q$ characters with $\lambda(-I)=-1$
occurs exactly once in $W_t$. Since the whole space is the direct sum of
the $W_t$, the $f_{t,\lambda}$ $(t\in K)$ form a basis of $B_\lambda$,
and $P(x,y)f_{t,\lambda}=\chi(yt)f_{t+x,\lambda}$.

If $x\ne0$, then $P(x,y)$ maps each $f_{t,\lambda}$ to
$\pm f_{t+x,\lambda}$, so its trace on $B_\lambda$ is $0$. If $x=0$,
its trace is $\sum_{t\in K}\chi(yt)$, which is $q$ if $y=0$ and $0$
otherwise. By \eqref{eq:4.1}, $P(v)^{-1}P(w)=\pm P(v+w)$, and
\eqref{eq:4.5} follows. If $\sum_w c_wP(w)=0$ on $B_\lambda$, then
multiplying by $P(v)^{-1}$ and taking traces gives $qc_v=0$ for every
$v$. Hence the restrictions of the $P(v)$ are linearly independent,
and since $\dim\operatorname{End}(B_\lambda)=q^2$, they form a basis
of $\operatorname{End}(B_\lambda)$.
\end{proof}

Note also that $\widehat d$ and $\widehat{\jmath}$ have rational
entries, since $\sqrt q\in\mathbb Z$.

\begin{lemma}\label{lem:4.2}
The kernel $\mathcal N_E$ of $\pi_E$ is a $2$-group of order
at most $q^2\,4^q$ with $(\mathcal N_E^2)^2=1$. In particular
$E$ is finite.
\end{lemma}

\begin{proof}
Let $g\in\mathcal N_E$. Then $g$ commutes with every $C_s$ and
acts trivially on $R/W$, so $gP(v)g^{-1}=\eta(v)P(v)$ with
$\eta(v)=\pm1$. By \eqref{eq:4.1}, $\eta$ is a character of $K^2$,
so by nondegeneracy $\eta(v)=\chi(\det(w,v))$ for some $w\in K^2$.
By \eqref{eq:4.2}, $P(w)^{-1}g$ commutes with every $P(v)$, so it
is a scalar $c_\lambda$ on each block $B_\lambda$. These scalars
lie in $\mathbb Q(i)$.
  Although we do not yet know that $g$ has finite order, $c_\lambda^q$
is a root of unity. Indeed, it is the determinant of $P(w)^{-1}g$
on $B_\lambda$. Since $g$ is a word in $\widehat d$ and
$\widehat{\jmath}=T\mathcal F$, this determinant is a product of
determinants of restrictions to $B_\lambda$ of $P(w)$, $\widehat d$,
$T$, $\mathcal F$ and their inverses. Each of these matrices preserves
$B_\lambda$ and has finite order. Hence $c_\lambda$ itself is a root
of unity and belongs to $\mu_4=\{\pm1,\pm i\}$.

Let $D_0$ consist of all matrices acting on each block as a scalar
in $\mu_4$. By \eqref{eq:4.1} the products $P(w)d_0$, with $w\in K^2$
and $d_0\in D_0$, form a group with central subgroup $D_0$ of order
$4^q$ and quotient a homomorphic image of $(K^2,+)$. Thus this group
is a $2$-group of order at most $q^2\,4^q$ and contains $\mathcal N_E$.
Finally, for $w=(x,y)$ we have
\[
 g^2|_{B_\lambda}=\chi(xy)c_\lambda^2 I_{B_\lambda}.
\]
All squares in $\mathcal N_E$ therefore lie in the elementary abelian
group of matrices acting as $\pm I$ on each block.
\end{proof}

\subsection{The trace of an element of order \texorpdfstring{$p$}{p}}\label{sec:E-trace}

\begin{lemma}\label{lem:4.3}
If $h\in E$ has order $p$, then on each block $B_\lambda$ the
characteristic polynomial of $h$ is the cyclotomic polynomial $\Phi_p$.
In particular $\operatorname{tr}(h^{-1})=-1$ on each block.
\end{lemma}

\begin{proof}
Since $\mathcal N_E$ is a $2$-group and $p$ is odd, $\bar h$
has order $p$. By the end of Section~\ref{sec:E-map}%
  and \eqref{eq:4.4}, the restriction of $hP(v)h^{-1}$ to
$B_\lambda$ is a scalar multiple of $P(\bar h^{[2]}v)$.
If $h$ were the identity on $B_\lambda$, then $P(v)$ would be a
scalar multiple of $P(\bar h^{[2]}v)$ there, so $\bar h^{[2]}v=v$
for every $v$ by \eqref{eq:4.5}, contradicting
Lemma~\ref{lem:2.2}(a). The restriction of $h$ to $B_\lambda$ is
defined over $\mathbb Q(i)$, and $x^p-1=(x-1)\Phi_p$, where $\Phi_p$
is irreducible over $\mathbb Q(i)$ because
$\mathbb Q(i,\zeta_p)=\mathbb Q(\zeta_{4p})$ has degree $2(p-1)$
over $\mathbb Q$. Since $\dim B_\lambda=q=p-1$, the characteristic
polynomial is either $(x-1)^q$ or $\Phi_p$. The first case would make
the restriction unipotent of finite order, hence the identity. So it
is $\Phi_p$, and $\operatorname{tr}(h^{-1})$ is the sum of the
primitive $p$th roots of unity, which is $-1$.
\end{proof}

\subsection{Counting commutators in two cosets}\label{sec:E-count}
Let $a,b\in E$ with $h=[a,b]$ of order $p$. Choose $X$ and $Y$
independently and uniformly in $aR$ and $bR$, and put $c=h^{-1}[X,Y]$.
Since $R$ is normal in $RE$, we have $c\in R$.
If $cW$ were uniform on $R/W$, we would have
$\Pr(c\in W)=1/|R/W|=q^{-3}$. We shall show that this probability
is strictly larger. In Section~\ref{sec:E-functional} we shall use
Lemma~\ref{lem:2.4} to deduce that $\gen{\bar a,\bar b}$ fixes a
nonzero linear functional on $R/W$. 

\begin{lemma}\label{lem:4.4}
With this notation,
\begin{equation}\label{eq:4.6}
  0<2\Pr(c=I)=\Pr(c\in W)-q^{-3}.
\end{equation}
\end{lemma}

\begin{proof}
Let $\mathbb E_X$, $\mathbb E_Y$ and $\mathbb E$ denote the averages
over $X$, over $Y$ and over both. First work on one block $B_\lambda$,
and let $M$ be any matrix in $\operatorname{End}(B_\lambda)$. For
fixed $Y$, write $X=ar$ with $r$ uniform in $R$. Averaging $r^{-1}Mr$
over $r\in R$ gives a matrix commuting with every $P(v)$, hence a
scalar, and it has the same trace as $M$. With $M=a^{-1}Y^{-1}a$
this gives $\mathbb E_X\bigl(X^{-1}Y^{-1}X\bigr)
=q^{-1}\operatorname{tr}(Y^{-1})I$. Next write $Y=\rho b$ with $\rho$
uniform in $R$. By \eqref{eq:4.4}, on $B_\lambda$ we have $\rho=\omega
P(v)$ with $\omega$ a scalar, so $\operatorname{tr}(Y^{-1})Y
=\operatorname{tr}(P(v)^{-1}b^{-1})P(v)b$, and $v$ is uniform in
$K^2$, since each $v$ occurs for exactly $2q$ elements $\rho\in R$.
Since the $P(v)$ form a basis of $\operatorname{End}(B_\lambda)$,
\eqref{eq:4.5} gives $M=q^{-1}\sum_v\operatorname{tr}(P(v)^{-1}M)P(v)$.
For $M=b^{-1}$ we obtain
\[
  \mathbb E_Y\bigl(\operatorname{tr}(Y^{-1})Y\bigr)
  =\frac{1}{q^2}\sum_{v\in K^2}
    \operatorname{tr}\bigl(P(v)^{-1}b^{-1}\bigr)P(v)\,b
  =\frac{I}{q}.
\]
Since $[X,Y]=(X^{-1}Y^{-1}X)Y$, we obtain
\[
  \mathbb E[X,Y]
  =\mathbb E_Y\bigl(\mathbb E_X(X^{-1}Y^{-1}X)\,Y\bigr)
  =q^{-1}\mathbb E_Y\bigl(\operatorname{tr}(Y^{-1})Y\bigr)
  =q^{-2}I
\]
on $B_\lambda$, and $\mathbb E\operatorname{tr}(c)
=q^{-2}\operatorname{tr}(h^{-1})=-q^{-2}$ there, by
Lemma~\ref{lem:4.3}. Summing over the $q$ blocks gives
$\mathbb E\operatorname{tr}_{\mathrm{tot}}(c)=-q^{-1}$, where
$\operatorname{tr}_{\mathrm{tot}}$ is the trace on the whole space.

On the whole space, $\pm P(x,y)C_s$ has a nonzero diagonal entry
only if $x=s=0$, and then its trace is $\pm\sum_{t,z}\chi(yt)$,
which is $\pm q^2$ if $y=0$ and $0$ otherwise. So
$\operatorname{tr}_{\mathrm{tot}}(c)$ equals $q^2$ if $c=I$, $-q^2$
if $c=-I$, and $0$ otherwise. Applying $\mathbb E$ gives
$\mathbb E\operatorname{tr}_{\mathrm{tot}}(c)
=q^2\bigl(\Pr(c=I)-\Pr(c=-I)\bigr)$, and comparing with
$\mathbb E\operatorname{tr}_{\mathrm{tot}}(c)=-q^{-1}$ gives
$\Pr(c=I)-\Pr(c=-I)=-q^{-3}$, which is \eqref{eq:4.6}. Finally
$\Pr(c=I)>0$, since $X=a$, $Y=b$ gives $c=I$.
\end{proof}

\subsection{The invariant functional and the proof of
Proposition~\ref{prop:3.1}(i)}\label{sec:E-functional}
Let $a,b\in E$ with $h=[a,b]$ of order $p$, and let
$\bar\Delta=\gen{\bar a,\bar b}\le S$, where $\bar a=\pi_E(a)$ and
$\bar b=\pi_E(b)$. Let $X,Y$ and $c=h^{-1}[X,Y]$ be as in
Section~\ref{sec:E-count}. Apply Lemma~\ref{lem:2.4} in $RE/W$ to
the abelian normal subgroup $\mathcal A=R/W$, with
$\Delta=\gen{aR,bR}\le RE/R$. The image of $\Delta$ in $S$ is
$\bar\Delta$, and $RE$ acts on $\mathcal A$ through its image in $S$,
so $[\mathcal A,\Delta]=[\mathcal A,\bar\Delta]$.
Since $[X,Y]$ modulo $W$ is uniformly distributed on
$h[\mathcal A,\bar\Delta]$, the class of $c$ modulo $W$ is uniformly
distributed on $[\mathcal A,\bar\Delta]$. Hence, by Lemma~\ref{lem:4.4},
\[
  \frac1{|[\mathcal A,\bar\Delta]|}
  =\Pr(c\in W)>\frac1{q^3}=\frac1{|\mathcal A|}.
\]
Under the identification $\mathcal A=\mathfrak{sl}_2(K)$, the subgroup
$[\mathcal A,\bar\Delta]=\sum_{g\in\bar\Delta}\mathcal A(g-1)$ is
the $K$-subspace spanned by the vectors $g^{-1}Ug-U$ with
$g\in\bar\Delta$ and $U\in\mathfrak{sl}_2(K)$. As it is proper,
there is a nonzero $K$-linear functional $\phi$ on $\mathfrak{sl}_2(K)$
vanishing on it, that is, with $\phi(g^{-1}Ug)=\phi(U)$ for all
$g\in\bar\Delta$ and $U$.

Write $\phi(U)=\operatorname{tr}(LU)$ with $L\in\mathrm M_2(K)$.
The trace form on $\mathrm M_2(K)$ is nondegenerate, and
$\mathfrak{sl}_2(K)$ is the orthogonal complement of $KI$.
In particular its restriction to $\mathfrak{sl}_2(K)$ has
radical $KI$, since the characteristic is two. 
Hence $L$ is not scalar, since $\phi\ne0$ and
$\operatorname{tr}(U)=0$ for every $U\in\mathfrak{sl}_2(K)$.
Since $\operatorname{tr}(Lg^{-1}Ug)=\operatorname{tr}(gLg^{-1}U)$,
the invariance of $\phi$ means that $gLg^{-1}-L$ is orthogonal to
$\mathfrak{sl}_2(K)$, that is, $gLg^{-1}=L+\kappa_g I$ with
$\kappa_g\in K$, for every $g\in\bar\Delta$. Since
$\kappa_{gg'}=\kappa_g+\kappa_{g'}$, the derived group
$\bar\Delta'$ centralizes $L$. Since $L$ is not scalar,
we may choose $v$ such that $v,Lv$ form a basis of $K^2$.
A matrix commuting with $L$ is determined by its value on $v$, so
if it sends $v$ to $\alpha v+\beta Lv$, it equals $\alpha I+\beta L$. 
Thus $\bar\Delta'$ is abelian.

Now $\bar h=[\bar a,\bar b]\in\bar\Delta'$ has order $p$, and
$C_S(\bar h)=\gen{\bar h}$ by Lemma~\ref{lem:2.2}(a). Hence
\[
 \gen{\bar h}\le\bar\Delta'\le C_S(\bar h)=\gen{\bar h},
\]
so $\bar\Delta'=\gen{\bar h}$ is normal in $\bar\Delta$. Therefore
$\bar a$ and $\bar b$ normalize $\gen{\pi_E([a,b])}$. This, together
with Lemma~\ref{lem:4.2}, proves Proposition~\ref{prop:3.1}(i).

\section{The auxiliary group \texorpdfstring{$H$}{H}}\label{sec:H}

In this section we construct the group $H$ of Proposition~\ref{prop:3.1}
and prove parts (ii) and (iii) of that proposition. This is the last
missing step in the proof of Theorem~\ref{thm:A}.

Like $E$, the group $H$ is generated by two explicit lifts of the
generators $d$ and $j$ of Section~\ref{sec:generators}. We construct $H$
inside a semidirect product with a Heisenberg-type kernel.

\subsection{The group}\label{sec:H-group}
Put $k=\sqrt q\ge 4$, $m=2(k+1)<q-1$ and $\mathcal T(c)=c+c^k$, the
trace $K\to\F_k$. For $a\in\mathbb Z$ let $I_a$ be the $K$-space of
functions $f\colon K^2\setminus\{0\}\to K$ with $f(cv)=c^a f(v)$ for
$c\in K^\times$, with $S$ acting by $(gf)(v)=f(g^{-1}v)$. For each point
$\omega\in\mathbb P^1$ we fix a representative
$v_\omega\in K^2\setminus\{0\}$, namely $v_t=(t,1)^{\mathsf T}$ for
$t\in K$ and $v_\infty=e_1=(1,0)^{\mathsf T}$, and for $f\in I_a$ we
write $f(\omega):=f(v_\omega)$. Since $f(cv_\omega)=c^a f(v_\omega)$,
the $q+1$ values $f(\omega)$ determine $f$ and can be prescribed
arbitrarily. These values may depend on the choice of representatives
unless $a\equiv 0\pmod{q-1}$. For $f\in I_a$ and $f'\in I_b$ the
pointwise product $ff'$, defined by $(ff')(v)=f(v)f'(v)$, lies in
$I_{a+b}$, and $g(ff')=(gf)(gf')$ for $g\in S$. The elements of $I_0$
are the functions $\mathbb P^1\to K$, and $(gf)(\omega)=f(g^{-1}\omega)$
for $f\in I_0$. Thus $I_0$ is the permutation module of $S$ on
$\mathbb P^1$.

A binary form $f=\sum_i c_i X^iY^{a-i}$ of degree $a\ge 0$ defines,
by evaluation at the vectors $v=(v_1,v_2)^{\mathsf T}$, an element of
$I_a$. If $a<q$, the form is determined by this function, since the
polynomial $f(t,1)$ has degree less than $q$. We then identify the two.
The group $S$ acts on forms by linear substitution. Since $k^2=q$, we
have $km=m+2(q-1)$, so $c^{km}=c^m$ for $c\in K^\times$. Hence if
$z\in I_{-m}$, then $z^k\in I_{-km}=I_{-m}$, and so
$\mathcal T(z):=z+z^k\in I_{-m}$. The map $z\mapsto\mathcal T(z)$ is
additive and commutes with $S$.

Let $\mathcal W$ be the set $I_{-m}\times I_m\times I_0$ with the
multiplication
\[
 (z,y,\varepsilon)(z',y',\varepsilon')
   =\bigl(z+z',\,y+y',\,\varepsilon+\varepsilon'+\mathcal T(z)y'\bigr).
\]
The map $(z,y')\mapsto\mathcal T(z)y'$ is biadditive and
$S$-equivariant. So $\mathcal W$ is a finite group on which $S$ acts
by automorphisms, $g(z,y,\varepsilon)=(gz,gy,g\varepsilon)$. Let
$\widehat H=\mathcal W\rtimes S$ be the semidirect product formed with
respect to the right action $w^g=g^{-1}\cdot w$ of $S$ on $\mathcal W$,
where $g\cdot w$ denotes the left action above. Here it is convenient to
write the factor from $\mathcal W$ first. We write $(g;z,y,\varepsilon)$
for the product $(z,y,\varepsilon)\,g$. Since $g\,w'=(g\cdot w')\,g$
for $w'\in\mathcal W$, we get
\[
 (g;z,y,\varepsilon)(g';z',y',\varepsilon')
  =\bigl(gg';\,z+gz',\,y+gy',\,\varepsilon+g\varepsilon'
       +\mathcal T(z)\cdot gy'\bigr).
\]
Put $P=XY$, let $z_*\in I_{-m}$ be given by
$z_*(t)=t^{-1}+t^{-(k+1)}$ for $t\ne 0$ and $z_*(0)=z_*(\infty)=0$,
let $\delta_\infty\in I_0$ be the function with $\delta_\infty(\infty)=1$
and $\delta_\infty(t)=0$ for $t\in K$, and let
\[
 H=\gen{\widetilde d,\widetilde{\jmath}},\qquad
 \widetilde d=(d;0,0,0),\qquad
 \widetilde{\jmath}=(j;z_*,X^2P^k,\delta_\infty).
\]
The projection $\pi_H\colon H\to S$ is onto, with kernel 
$\mathcal N_H=M_0=H\cap\mathcal W$. Let $\mathcal Z$ be the subgroup of $\mathcal W$
given by $z=y=0$, and put $M_1=H\cap\mathcal Z$. Since
$\mathcal Z\simeq I_0$ is central in $\mathcal W$ and
$\mathcal W/\mathcal Z\simeq I_{-m}\oplus I_m$, the factors $M_0/M_1$
and $M_1$ are elementary abelian, so $(M_0^2)^2=1$.
 Conjugation by $\mathcal W$ is trivial on
$\mathcal W/\mathcal Z$ and on $\mathcal Z$. The natural embeddings
\[
 M_0/M_1\hookrightarrow\mathcal W/\mathcal Z\simeq I_{-m}\oplus I_m,
 \qquad M_1\hookrightarrow\mathcal Z\simeq I_0
\]
are $H$-equivariant. Thus, for $\gamma\in H$ lying over $g\in S$, the
right action $\alpha\mapsto\alpha^\gamma$ on either factor is induced
by the left action of $g^{-1}$ on the corresponding ambient space.

\subsection{Three identities}\label{sec:H-identities}
 For $g=1$ the identities of Lemma~\ref{lem:5.1} will
exclude nonzero fixed points of elements of order $p$ on both kernel factors.
For $g=u_1$ they will determine the coordinates at $\infty$ of every
involution lifting $u_1$.

Let $\mathcal Q=\gen{X^2,P,Y^2}_K$ and set
$\partial(rX^2+sP+tY^2)=s$. The polar form of $A\in\mathcal Q$ is
$(\partial A)\det$ (Section~\ref{sec:norm}), so $\partial$ is
$S$-invariant. Hence so are
\[
 \mathcal U=\ker\partial=\gen{X^2,Y^2}_K
 \quad\text{and}\quad
 M=\gen{AB^k:A,B\in\mathcal U}_K
   =\gen{X^m,X^{2k}Y^2,X^2Y^{2k},Y^m}_K .
\]
For $g\in S$ put $\Delta_g=gP+P$. Since $\partial$ is $S$-invariant,
$\partial\Delta_g=0$, so $\Delta_g\in\mathcal U$.

 The third identity prescribes $\sum_{\mathbb P^1}\varepsilon$.
To verify it for a product we must sum the cross term $\mathcal T(z)\,gy'$.
The functional $\lambda_g$ below will give this sum in terms of $g$ and $h$
when the two factors lie over $g$ and $h$. 

Given $A=rX^2+sP+tY^2$, we define the bilinear form
\[
 \beta_A(v,w)=v^{\mathsf T}\begin{pmatrix}r&0\\s&t\end{pmatrix}w
              =rv_1w_1+sv_2w_1+tv_2w_2 .
\]
Note that $\beta_A(v,v)=A(v)$. For $g=(g_{il})\in S$ put
\[
 \lambda_g(A)=\beta_A(ge_1,ge_2)
     =rg_{11}g_{12}+sg_{12}g_{21}+tg_{21}g_{22},
 \qquad \ell_g=\lambda_g(P)=g_{12}g_{21}.
\]
For every $v$ we have $\beta_A(gv,gv)=A(gv)=(g^{-1}A)(v)
=\beta_{g^{-1}A}(v,v)$. Hence the bilinear form
$\beta_A(gv,gw)-\beta_{g^{-1}A}(v,w)$ is alternating, so it equals
$c\cdot\det(v,w)$ for some $c\in K$. Evaluating at $(e_1,e_2)$, where
$\beta_{g^{-1}A}$ vanishes, we get $c=\lambda_g(A)$, that is,
\[
 \beta_A(gv,gw)=\beta_{g^{-1}A}(v,w)+\lambda_g(A)\det(v,w).
\]
Let $h\in S$. Putting $v=he_1$, $w=he_2$ and using
$\det(he_1,he_2)=\det h=1$, we obtain
\begin{equation}\label{eq:5.1}
 \lambda_{gh}(A)=\lambda_g(A)+\lambda_h(g^{-1}A),
\end{equation}
that is, $g\mapsto\lambda_g$ is a $1$-cocycle with values in the dual of
$\mathcal Q$. Note that $\lambda_1=0$ and $\ell_{g^{-1}}=\ell_g$.
Taking $h=g^{-1}$ and $A=gP$ in \eqref{eq:5.1} gives
$\lambda_g(gP)=\ell_{g^{-1}}=\ell_g$ for every $g\in S$. Taking $A=ghP$
in \eqref{eq:5.1} gives
$\ell_{gh}=\lambda_{gh}(ghP)=\lambda_g(ghP)+\lambda_h(hP)
=\lambda_g(ghP)+\ell_h$. Since $g\Delta_h=ghP+gP$, adding the two
identities we obtain
\begin{equation}\label{eq:5.2}
 \lambda_g(g\Delta_h)=\ell_{gh}+\ell_g+\ell_h.
\end{equation}
For $z\in I_{-m}$ and $f\in I_m$ let
$\gen{z,f}=\sum_{\omega\in\mathbb P^1}z(\omega)f(\omega)$.
This pairing is $S$-invariant.

\begin{lemma}\label{lem:5.1}
Every $(g;z,y,\varepsilon)\in H$ satisfies, for all $A,B\in\mathcal Q$,
\[
 \textup{(a)}\ \gen{z,AB^k}=(\partial A)\lambda_g(B)^k,\qquad
 \textup{(b)}\ y\equiv\Delta_g P^k\pmod M,\qquad
 \textup{(c)}\ \textstyle\sum_{\mathbb P^1}\varepsilon=\ell_g .
\]
Moreover $x=\mathcal T(z)$ satisfies
\begin{equation}\label{eq:5.3}
 \gen{x,AB^k}=(\partial A)\lambda_g(B)^k+\lambda_g(A)(\partial B)^k,
\end{equation}
so in particular $x$ annihilates $M$.
\end{lemma}

\begin{proof}
For $\widetilde d$ all right-hand sides vanish. For $\widetilde{\jmath}$
we have $\lambda_j(rX^2+sP+tY^2)=s+t$, $\ell_j=1$ and $\Delta_j=X^2$,
so (b) and (c) hold. Both sides of (a) are linear in $A$ and
$k$-semilinear in $B$, so take $A=X^iY^{2-i}$, $B=X^lY^{2-l}$.
Since $\sum_{t\ne0}t^e$ is $1$ if $(q-1)\mid e$ and $0$ otherwise,
and the nine exponents $i+kl$ are distinct for $k\ge4$ and at
most $m<q-1$, the sum $\gen{z_*,AB^k}$ is $1$ if $i+kl\in\{1,k+1\}$,
that is, $i=1$ and $l\le 1$, and $0$ otherwise. This is
$(\partial A)\lambda_j(B)^k$.

Next, if an element $(g;z,y,\varepsilon)$ of $\widehat H$ satisfies (a),
then it satisfies \eqref{eq:5.3}. Interchanging $A$ and $B$ in (a) and
raising to the $k$th power gives $\gen{z^k,AB^k}=\lambda_g(A)(\partial B)^k$,
since $c^{k^2}=c$ for $c\in K$, and adding (a) gives \eqref{eq:5.3}.

Now let $(g;z,y,\varepsilon)$ and $(h;z',y',\varepsilon')$
satisfy (a)--(c). For the product, since the pairing and $\partial$
are $S$-invariant,
\[
 \gen{gz',AB^k}=\gen{z',(g^{-1}A)(g^{-1}B)^k}
               =(\partial A)\lambda_h(g^{-1}B)^k .
\]
Hence, by \eqref{eq:5.1},
\[
 \gen{z+gz',AB^k}=(\partial A)\bigl(\lambda_g(B)+\lambda_h(g^{-1}B)\bigr)^k
                   =(\partial A)\lambda_{gh}(B)^k ,
\]
which is (a). For (b), $\Delta_{gh}=\Delta_g+g\Delta_h$ and
$g(\Delta_h P^k)=(g\Delta_h)(P+\Delta_g)^k\equiv(g\Delta_h)P^k\pmod M$.
For (c), the sum of the last coordinate is $\ell_g+\ell_h+\gen{x,gy'}$,
and $\gen{x,gy'}=\gen{x,(g\Delta_h)P^k}=\lambda_g(g\Delta_h)$ by
\eqref{eq:5.3}. Now apply \eqref{eq:5.2}. So the elements of the finite
group $\widehat H$ satisfying (a)--(c) form a subgroup containing
$\widetilde d$ and $\widetilde{\jmath}$.
\end{proof}

\begin{proof}[Proof of Proposition~\ref{prop:3.1}(iii)]
An element of order $p$ in $H$ maps to a generator of some $Q\le S$ of
order $p$, which acts regularly on $\mathbb P^1$ by Lemma~\ref{lem:2.2}(a).
So a $Q$-fixed element of $I_0$ is constant and equal to its sum over
$\mathbb P^1$. The form $P_Q=\sum_{g\in Q}gP$ is $Q$-invariant with
$\partial P_Q=1$. Its zero set is $Q$-invariant, so it is empty, as a
nonzero quadratic form has at most two projective zeros.
Let $(1;z,y,\varepsilon)\in M_0$ with $(z,y)$ fixed by $Q$. Then
$zP_Q^{k+1}\in I_0$ is constant with sum $\gen{z,P_QP_Q^k}=0$ by
Lemma~\ref{lem:5.1}(a), so $z=0$.
 The quotient $y/P_Q^{k+1}$ is a $Q$-fixed element of $I_0$ and is
therefore constant on $\mathbb P^1$. Thus $y=cP_Q^{k+1}$ as functions.
Since $y\in M$ by Lemma~\ref{lem:5.1}(b), both sides are forms of degree
$m<q$, so the equality holds as an identity of forms.
In this formula, the coefficient of $X^{k+1}Y^{k+1}$ is $c$ on the right,
coming only from $P\cdot P^k$, and $0$ in $y$, since $y$ belongs to $M$.
So $y=0$. Finally, a $Q$-fixed $\varepsilon$ in $M_1$ is constant with
sum $\ell_1=0$, hence zero.
\end{proof}

\subsection{Commutators and inverters in \texorpdfstring{$H$}{H}}\label{sec:H-inverters}
It remains to prove Proposition~\ref{prop:3.1}(ii).
Let $h=u_1=\left(\begin{smallmatrix}1&1\\0&1\end{smallmatrix}\right)$.
It fixes $\infty$ and interchanges $t$ and $t+1$ without rescaling
the representatives, so $(hf)(t)=f(t+1)$ and $(hf)(\infty)=f(\infty)$.
Put $D=1+h$. Then $\lambda_h(rX^2+sP+tY^2)=r$, $\ell_h=0$ and
$\Delta_h=Y^2$.

\begin{lemma}\label{lem:5.2}
If $r=(h;z,y,\varepsilon)\in H$ satisfies $r^2=1$ and $x=\mathcal T(z)$,
then $z(\infty)=1$, $x(\infty)=0$, $y(\infty)=0$ and
$\varepsilon(\infty)=1$.
\end{lemma}

\begin{proof}
The equation $r^2=1$ says that $hz=z$, $hy=y$ and $D\varepsilon=xy$.
The form $A=X^2+P$ is $h$-fixed with $A(\infty)=1$, so in
$\gen{z,A^{k+1}}$ the terms at $t$ and $t+1$ cancel, and
Lemma~\ref{lem:5.1}(a) gives $z(\infty)=(\partial A)\lambda_h(A)^k=1$.
Hence $x(\infty)=\mathcal T(1)=0$.

By Lemma~\ref{lem:5.1}(b), $y\equiv Y^2P^k\equiv Db_0\pmod M$
with $b_0=X^2P^k$, so $y+Db_0$ is an $h$-fixed element of $M$.
On $M$ we have $D^2=0$, $D(X^2Y^{2k})=Y^m$ and
$D(X^m)=X^{2k}Y^2+X^2Y^{2k}+Y^m$, so $D$ has rank two and $M^h=DM$.
Hence $y=Db$ with $b\in b_0+M$, and $y(\infty)=0$.

Finally $\sum_{\mathbb P^1}\varepsilon=\ell_h=0$.
Summing over one point of each pair $\{t,t+1\}$ and using
$x(t)=x(t+1)$, $x(\infty)=0$,
\[
 \varepsilon(\infty)
   =\sum_{\{t,t+1\}}\bigl(\varepsilon(t)+\varepsilon(t+1)\bigr)
   =\sum_{\{t,t+1\}}x(t)\bigl(b(t)+b(t+1)\bigr)
   =\gen{x,b}=\gen{x,X^2P^k}=1,
\]
since $x$ annihilates $M$ and $\lambda_h(X^2)=1$ in \eqref{eq:5.3}.
\end{proof}

\begin{proof}[Proof of Proposition~\ref{prop:3.1}(ii)]
Suppose that a commutator $r=[\rho_1,\rho_2]\in H$ inverts $u\in H$ of
order $p$. Then $\bar r$ is a reflection by Lemma~\ref{lem:2.2}(b), and
$r^2\in C_{M_0}(u)=1$ by Lemma~\ref{lem:2.3}(a) and
 Proposition~\ref{prop:3.1}(iii).
By Lemma~\ref{lem:2.2}(c) we may conjugate so that $\bar r=h$.
Let $g_i=\bar\rho_i$. From $g_2^{-1}g_1g_2=g_1h$,
$g_1^{-1}g_2g_1=g_2h$ and $\operatorname{tr}(gh)=\operatorname{tr}g+g_{21}$
we get $(g_1)_{21}=(g_2)_{21}=0$, so both fix $\infty$.

Let $\gamma=(g;z,y,\varepsilon)\in H$, where $g$ is
upper triangular with diagonal entries $c,c^{-1}$. Put
\[
 \mu_\gamma=c^m=(c^{k+1})^2\in\F_k^\times,\qquad
 (z_\gamma,x_\gamma,y_\gamma,\varepsilon_\gamma)
 =(z(\infty),\mathcal T(z(\infty)),y(\infty),\varepsilon(\infty)).
\]
Since $g^{-1}e_1=c^{-1}e_1$, we have $(gf)(\infty)=c^{-a}f(\infty)$ for
$f\in I_a$. Thus $g$ multiplies the values at $\infty$ of $z$ and
$\mathcal T(z)$ by $\mu_\gamma$, that of $y$ by $\mu_\gamma^{-1}$,
and fixes that of $\varepsilon$. 
Hence on the preimage of the stabilizer of $\infty$, the values
at $\infty$ give homomorphisms $\gamma\mapsto(\mu_\gamma,z_\gamma)$
to the affine group of $K$ and
$\gamma\mapsto(\mu_\gamma,x_\gamma,y_\gamma,\varepsilon_\gamma)$
to the group $\Gamma$ of tuples in $\F_k^\times\times K^3$ with law
\[
 (\mu,x,y,\varepsilon)(\mu',x',y',\varepsilon')
   =(\mu\mu',\,x+\mu x',\,y+\mu^{-1}y',\,
     \varepsilon+\varepsilon'+x\mu^{-1}y').
\]
By Lemma~\ref{lem:5.2}, $z_r=1$ and $r$ maps to the central element
$(1,0,0,1)$ of $\Gamma$.

\interlinepenalty=10000
If $\mu_{\rho_1}=\mu_{\rho_2}=1$, then $\gamma\mapsto z_\gamma$ is additive
on $\gen{\rho_1,\rho_2}$, so $z_r=0$, a contradiction.
Otherwise one of the two, say $\rho_1$, has $\mu_{\rho_1}\ne1$.
Forgetting $\varepsilon$ maps $\Gamma$ onto the group $\bar\Gamma$
of affine maps $(s,t)\mapsto(\mu s+x,\mu^{-1}t+y)$ of $K^2$, with
central kernel. The images of $\rho_1$ and $\rho_2$ in $\bar\Gamma$
commute, because that of $r$ is trivial. The first has a unique fixed
point in $K^2$, so the second fixes it too. The stabilizer of a point in
$\bar\Gamma$ is isomorphic to $\F_k^\times$, hence cyclic, and its
preimage in $\Gamma$ is a central extension of a cyclic group, hence
abelian. So $r$ has trivial image in $\Gamma$, a contradiction.
\end{proof}

This completes the proof of Proposition~\ref{prop:3.1}, and hence of
Theorem~\ref{thm:A}.

\section{Metabelian kernels and the proof of Theorem~\ref{thm:B}}\label{sec:B}

Let $G,C$ be as in Theorem~\ref{thm:B}. Work first in $Y=G/C'$, with
abelian kernel $V=C/C'$ over $S$. Bars denote images in $S$.

\textit{Step 1. An inverter in a derived subgroup.}
Choose $u\in Y$ of order $p$. Since $p\nmid |V|$, $\gen{u}$ is a Sylow
$p$-subgroup of $V\gen{u}$.
 Choose a reflection $h\in N_S(\gen{\bar u})$ and lift it to $r\in Y$.
Then $r$ normalizes $V\gen{u}$, the full preimage of $\gen{\bar u}$.
By Sylow's theorem, we may multiply $r$ on the right by an element of $V$
so that it normalizes $\gen{u}$, since $V\gen{u}=\gen{u}V$.
As $h$ inverts $\bar u$ and $\gen{u}\cap V=1$, we have $u^r=u^{-1}$. 
After conjugation we may assume that the unique fixed point of $h$ 
is $\infty$. Let $B_\infty=U\rtimes T_0$ be the stabilizer of $\infty$ in $S$,
where $U$ is the group of translations and $T_0$ the group of nonzero scalings,
and let $Y_\infty$ be the preimage of $B_\infty$ in $Y$. Note that
$r\in Y_\infty$.

We first replace $r$ by an element of $Y_\infty'$ that also inverts $u$
and has the same image in $S$. The powers $u^i$, $0\le i<p$, form a right
transversal of $Y_\infty$ in $Y$, since $\bar u$ is regular on $\mathbb P^1$.
Let $\operatorname{Ver}\colon Y\to Y_\infty/Y_\infty'$ be the transfer.
Since $u^ir=ru^{-i}$, $r\in Y_\infty$, and $u^iv=v^{u^{-i}}u^i$ with
$v^{u^{-i}}\in V\le Y_\infty$ for $v\in V$, we get
\[
 \operatorname{Ver}(r)=r^pY_\infty',\qquad
 \operatorname{Ver}(v)=\biggl(\prod_{i=0}^{p-1}v^{u^i}\biggr)Y_\infty'
 \quad(v\in V).
\]
In the second formula we have reindexed the product by $i\mapsto-i$
modulo $p$, using the fact that $V$ is abelian. 
Since $Y/V\simeq S$ is perfect, $Y=VY'$, so
$\operatorname{Ver}(Y)=\operatorname{Ver}(V)$. The product above lies in
$C_V(u)$ because $V$ is abelian. Hence there is $v_0\in C_V(u)$ with
$\operatorname{Ver}(r)=v_0Y_\infty'$, and as $p$ is odd
\[
 r_0=r^pv_0^{-1}\in Y_\infty',\qquad
 \bar r_0=h,\qquad u^{r_0}=u^{-1}.
\]

\textit{Step 2. The inverter is a commutator.}
We claim that $Y_\infty'\cap V=[V,Y_\infty]$. Pass to
$\widetilde Y=Y_\infty/[V,Y_\infty]$, in which $Z_0=V/[V,Y_\infty]$
is central. The preimage $A$ of $U$ in $\widetilde Y$ is abelian by
Lemma~\ref{lem:2.5}, applied with the conjugation action of $\widetilde Y$.
If $\sigma\in\widetilde Y$ lifts a generator of $T_0$, then
$\widetilde Y=A\gen{\sigma}$, so
$\widetilde Y'=[A,\sigma]=\{[a,\sigma]:a\in A\}$, because $A$ is abelian
and normal. If $[a,\sigma]\in Z_0$, then the image of $a$ in $U$ is fixed
by a nontrivial scaling and hence trivial, so $a\in Z_0$ and $[a,\sigma]=1$.
This proves the claim.

The map $s\mapsto[s,\bar\sigma]$ is a bijection of $U$. Choose $s\in U$
with $[s,\bar\sigma]=h$. Since $s\ne1$, the elements $s$ and $\bar\sigma$
generate $B_\infty$. By Lemma~\ref{lem:2.4}, the commutators of all lifts
of $s$ and $\bar\sigma$ to $Y_\infty$ fill a coset of $[V,Y_\infty]$ in
$Y_\infty'$. By the claim, this coset is the whole fibre of $Y_\infty'$
over $h$. In particular $r_0$ is a commutator in $Y$.

\begin{samepage}
\textit{Step 3. Lifting to $G$.}
Lift $r_0$ to a commutator $a\in G$ and $u$ to an element $b\in G$ of order
$p$, which is possible since $p\nmid |C'|$. In $C'\gen{b}$, Sylow's theorem
gives $d\in C'$ with $b^a=(b^{-1})^d$. Indeed, $\gen{b^a}$ and $\gen{b}$ are
Sylow $p$-subgroups of $C'\gen{b}$, and the projection to $Y$ determines the
power. Hence $b^{ad^{-1}}=b^{-1}$, that is, $ad^{-1}$ inverts $b$.
Each power $b^j$ is a commutator, since $[ad^{-1},b^k]=b^{2k}$ and $2$ is
invertible modulo $p$.
 Since $a$ itself is a commutator, $[a,b^j]$ is a
$\delta_2$-value. For $p\nmid j$ we have
\[
 [a,b^j]b^{-2j}=(b^j)^d b^{-j}=[d,b^{-j}]\in[C',b^{-2j}],
\]
since $b^{-j}$ and $b^{-2j}$ generate the same cyclic group.
Indeed, for $g\in\gen{b}$ and $s\ge1$ the identity
$g^s-1=(g-1)(1+g+\cdots+g^{s-1})$ gives $[C',g^s]\le [C',g]$.
As $C'$ is abelian, the map $c\mapsto[c,b^{-2j}]$ is a homomorphism
from $C'$ onto $[C',b^{-2j}]$. Thus there exists $c\in C'$ such that
\[
 [d,b^{-j}]=[c,b^{-2j}]=(b^{2j})^c b^{-2j}.
\]
Hence $[a,b^j]=(b^{2j})^c$. 
Since the set of $\delta_2$-values is closed under conjugation and $b^{2j}$
runs over all nontrivial powers of $b$, every element of $\gen{b}$ is a
$\delta_2$-value. All elements of order $p$ of $G$ are conjugate to elements
of $\gen{b}$, which proves Theorem~\ref{thm:B}.
\end{samepage}

 Steps~1 and~2 also show that the kernel $M_0$ of $\pi_H$ in
Proposition~\ref{prop:3.1} is nonabelian. Indeed, if $M_0$ were abelian,
we could take $G=H$ and $C=M_0$, so $Y=H$. We would then obtain a
commutator in $H$ inverting an element of order $p$, contrary to part~(ii).
Since both $M_0/M_1$ and $M_1$ are abelian, it follows that $M_0>M_1>1$.

\begin{remark}\label{rem:6.1}
 In the group $G=F/N_3$ of Theorem~\ref{thm:A}, every element of order $p$
is the square of a $\delta_2$-value of order $2p$.

Let $x\in G$ have order $p$ and put $A=N_2/N_3$. Write bars for images in
$G/A=F/N_2$. Since $A$ is a $2$-group, $\bar x$ has order $p$.
Choose $s$ with $2s\equiv1\pmod p$. The group $N/N_2$ is metabelian,
since both $N/N_1$ and $N_1/N_2$ are elementary abelian.
By Theorem~\ref{thm:B}, $\bar x^s$ is a $\delta_2$-value in $F/N_2$.
Lifting its four arguments to $G$ gives $y\in G_{\delta_2}$ with
$\bar y=\bar x^s$. Now $y^p\in A$ and $A$ has exponent two.
Theorem~\ref{thm:A} rules out $|y|=p$, so $|y|=2p$.

Thus $y^2$ and $x$ have order $p$ and the same image modulo $A$.
Their cyclic subgroups are Sylow $p$-subgroups of $A\gen{x}=\gen{x}A$,
so $(y^2)^a\in\gen{x}$ for some $a\in A$. Projection is injective on
$\gen{x}$, whence $(y^a)^2=x$. Finally, $y^a$ is again a $\delta_2$-value.
Thus, for every Sylow $p$-subgroup $P$ of $G$,
\[
 P\cap G_{\delta_2}=\{1\},\qquad
 P\subseteq\{y^2:y\in G_{\delta_2}\}.
\]
\end{remark}

\medskip
\noindent\textbf{Declaration on the use of generative AI.}
The authors used OpenAI's ChatGPT and  Anthropic's Claude  to assist with literature searches,
the development and checking of proofs, 
and the organization and editing of the manuscript. The authors take
full responsibility for the originality, accuracy and integrity of the
manuscript, including all results, proofs and references.


\medskip
\noindent\textsc{Eloisa Detomi}, Dipartimento di Matematica ``Tullio Levi-Civita'',
Universit\`a di Padova, Italy.\\
ORCID \href{https://orcid.org/0000-0002-3091-9857}{0000-0002-3091-9857}\\
\hspace*{1em}\textit{Email address:}
\href{mailto:eloisa.detomi@unipd.it}{eloisa.detomi@unipd.it}

\smallskip
\noindent\textsc{Andrea Lucchini}, Dipartimento di Matematica ``Tullio Levi-Civita'',
Universit\`a di Padova, Italy.\\
ORCID \href{https://orcid.org/0000-0002-2134-4991}{0000-0002-2134-4991}\\
\hspace*{1em}\textit{Email address:}
\href{mailto:lucchini@math.unipd.it}{lucchini@math.unipd.it}

\smallskip
\noindent\textsc{Marta Morigi}, Dipartimento di Matematica,
Universit\`a di Bologna, Piazza di Porta San Donato 5, 40126 Bologna, Italy.\\
ORCID \href{https://orcid.org/0000-0002-9066-8818}{0000-0002-9066-8818}\\
\hspace*{1em}\textit{Email address:}
\href{mailto:marta.morigi@unibo.it}{marta.morigi@unibo.it}

\end{document}